\documentclass[a4paper,12pt]{article}

\usepackage[T1]{fontenc}
\usepackage[top=3.0cm,bottom=3.0cm,left=2.25cm,right=2.25cm]{geometry}
\usepackage{amsmath,amsthm,mathrsfs,graphicx,amsfonts}
\usepackage{bm}
\usepackage{cases}
\usepackage[english]{babel}
\usepackage{latexsym}
\usepackage{txfonts}
\usepackage[numbers,sort&compress]{natbib}
\usepackage[natural]{xcolor}
\usepackage{rotating}
\usepackage{mathtools}
\usepackage{enumitem}
\usepackage{tikz}
\usetikzlibrary{calc,decorations.pathreplacing,arrows.meta,backgrounds}
\usepackage{subcaption}

\makeatletter
\def\@maketitle{
  \newpage
  \null
  \vskip 2em
  \begin{center}
  \let\footnote\thanks
    {\LARGE \@title \par}
    \vskip 1.5em
    {\large
      \lineskip .5em
      \parbox{\textwidth}{\centering\@author}
      \par
    }
    \vskip 1em
    {\large \@date}
  \end{center}
  \par
  \vskip 1.5em}
\makeatother

\newtheorem{lemma}{Lemma}[section]
\newtheorem{theorem}[lemma]{Theorem}
\newtheorem{corollary}[lemma]{Corollary}
\newtheorem{proposition}[lemma]{Proposition}

\DeclareMathOperator{\dist}{dist}

\usepackage[colorlinks=false, pdfborder={0 0 0}]{hyperref}

\tikzset{
  vtx/.style={circle, fill=black, inner sep=1.35pt, outer sep=0pt},
  hvtx/.style={circle, fill=white, draw=black, line width=0.8pt, inner sep=1.35pt, outer sep=0pt},
  baseedge/.style={draw=black!75, line width=0.9pt},
  highedge/.style={draw=blue!55!black, line width=1.65pt},
  softfill/.style={fill=blue!16, draw=none}
}

\begin{document}

\title{Pancyclicity of graphs containing a triangle\\under the Chv\'atal--Erd\H{o}s condition}
\date{}

\author{
Zhen Liu\thanks{ Center for Discrete Mathematics, Fuzhou University, Fuzhou, Fujian 350003, China. Email: 1552580575@qq.com}
~~~
Caihong Yang \thanks{ School of Mathematics and Physics, China University of Geosciences, Wuhan, China. Research supported by the Scientific Research Funds at China University of Geosciences (Wuhan) (Project No.~2026039). Email: yangch@cug.edu.cn}
~~~
Qinghou Zeng\thanks{ Center for Discrete Mathematics, Fuzhou University, Fuzhou, Fujian 350003, China. Research supported by National Key R\&D Program of China (Grant No. 2023YFA1010202) and National Natural Science Foundation of China (Grant No. 12371342).
Email: zengqh@fzu.edu.cn}
}

\maketitle

\begin{abstract}
A classic theorem of Chv\'atal and Erd\H{o}s (1972) states that
every graph $G$ on at least three vertices satisfying
$\kappa(G) \ge \alpha(G)$ is Hamiltonian, where $\kappa(G)$
and $\alpha(G)$ denote the vertex-connectivity and independence
number of $G$, respectively.
We prove that every sufficiently large graph $G$ containing
a triangle and satisfying $\kappa(G) \ge \alpha(G)$ is pancyclic,
that is, it contains cycles of every length from $3$ to $|G|$.
This establishes, for all sufficiently large graphs, the strengthening of the Jackson-Ordaz conjecture suggested by Letzter in her concluding remarks.
Together with Lou's theorem (1996), our result implies that
every sufficiently large graph $G$ satisfying
$\kappa(G) \ge \alpha(G)$ is either a balanced complete bipartite
graph or contains cycles of every length from $4$ to $|G|$.
This also confirms the conjecture of Amar, Fournier, and Germa
(1991) for all sufficiently large graphs.
\end{abstract}

\section{Introduction}

A graph $G$ is \emph{Hamiltonian} if it contains a cycle through
all its vertices (see the surveys \cite{Gou14, KO14}).
It is \emph{pancyclic} if it contains cycles of every length
from $3$ to $|G|$.
Dirac \cite{Dir52} proved that every graph on $n \ge 3$ vertices
with minimum degree at least $n/2$ is Hamiltonian.
In 1971, Bondy \cite{Bon71} strengthened this theorem.
He showed that every such graph is pancyclic unless it is a
balanced complete bipartite graph.
In 1973, Bondy \cite{Bon73} proposed a meta-conjecture.
It states that almost every nontrivial sufficient condition
for Hamiltonicity also implies pancyclicity, except possibly
for a simple family of graphs.
Several results support this meta-conjecture
(see, for example, \cite{BS90, Cla81, DMCS24c}).

Chv\'atal and Erd\H{o}s \cite{CE72} proved in 1972 that every
graph $G$ on at least three vertices with
$\kappa(G) \ge \alpha(G)$ is Hamiltonian.
Here $\kappa(G)$ and $\alpha(G)$ denote the vertex-connectivity
and independence number of $G$, respectively, with
$\kappa(K_n) = n - 1$.
Bondy's meta-conjecture suggests asking when this condition
also implies pancyclicity.
Balanced complete bipartite graphs satisfy
$\kappa(G) = \alpha(G)$ but contain no odd cycles.
Bauer, van den Heuvel, and Schmeichel \cite{BvdHS95} also
constructed infinite families of non-bipartite, triangle-free
graphs $G$ with $\kappa(G) = \alpha(G)$.
These graphs are not pancyclic because they contain no triangles.
Lou \cite{Lou96} confirmed a conjecture of Amar, Fournier,
and Germa \cite{AFG91} on triangle-free graphs.
He proved that every triangle-free graph $G$ with
$\kappa(G) \ge \alpha(G)$ contains cycles of every length
from $4$ to $|G|$, unless $G \cong C_5$ or $G$ is a balanced
complete bipartite graph.
Thus, apart from these exceptions, $3$ is the only missing
cycle length.

These results suggest that every graph $G$ containing a triangle
and satisfying $\kappa(G) \ge \alpha(G)$ should be pancyclic.
Several cases are already known.
The results of Amar, Fournier, and Germa \cite{AFG91} imply
this conclusion when $\alpha(G) \le 3$.
Brandt, Faudree, and Goddard \cite{BFG98} proved that an
$n$-vertex Hamiltonian graph $G$ is pancyclic if it contains
a triangle and satisfies $\delta(G) \ge n/4 + 250$.
Under the condition $\kappa(G) \ge \alpha(G)$, the graph is
Hamiltonian and $\delta(G) \ge \alpha(G)$.
Their result therefore applies when
$\alpha(G) \ge n/4 + 250$, or equivalently,
$n \le 4\alpha(G) - 1000$.
Other results apply when $n$ is large compared with $\alpha(G)$.
Erd\H{o}s \cite{Erd74} proved that a Hamiltonian graph is
pancyclic if its order is sufficiently large compared with
its independence number.
Under the condition $\kappa(G) \ge \alpha(G)$, Flandrin,
Li, Marczyk, Schiermeyer, and Wo\'zniak
\cite{FLMSW06} also proved pancyclicity when
$n \ge 2R(4\alpha(G), \alpha(G)+1)$, where $R(s,t)$ denotes
the usual Ramsey number.
More recently, Dragani\'c, Munh\'a Correia, and Sudakov
\cite{DMCS24a} settled a conjecture of Erd\H{o}s.
They proved that, for every fixed $\varepsilon > 0$,
every sufficiently large Hamiltonian graph $G$ with
$n \ge (2+\varepsilon)\alpha(G)^2$ is pancyclic.
These results do not give an order threshold independent
of $\alpha(G)$ for graphs containing a triangle and
satisfying $\kappa(G)=\alpha(G)$.

In their 1990 survey, Jackson and Ordaz \cite{JO90} conjectured
that every graph $G$ with $\kappa(G) > \alpha(G)$ is pancyclic.
In 2010, Keevash and Sudakov \cite{KS10} proved that
$\kappa(G) \ge 600\alpha(G)$ is sufficient for pancyclicity.
Using results from \cite{DMCS24a}, Dragani\'c, Munh\'a Correia,
and Sudakov \cite{DMCS24b} proved an asymptotic form of the
conjecture.
They showed that, for every fixed $\varepsilon > 0$,
every sufficiently large graph $G$ with
$\kappa(G) \ge (1+\varepsilon)\alpha(G)$ is pancyclic.
Letzter \cite{Let26} then proved the conjecture for all
sufficiently large graphs, with an order threshold independent
of $\alpha(G)$.

The condition $\kappa(G)>\alpha(G)$ guarantees that every
vertex of $G$ lies in a triangle, since every neighbourhood
has more than $\alpha(G)$ vertices and hence contains an edge.
This suggests a natural strengthening of Letzter's theorem:
every graph $G$ containing a triangle and satisfying
$\kappa(G)\ge\alpha(G)$ is pancyclic.
Letzter stated this conjecture in the introduction and
Section~7 of the same paper, noting that some steps of her
proof do not extend directly to the case
$\kappa(G)=\alpha(G)$.
In this paper, we prove this conjecture for all sufficiently
large graphs.

\begin{theorem}\label{thm:main}
There exists an absolute constant $n_0$ such that every graph
$G$ on at least $n_0$ vertices that contains a triangle and
satisfies $\kappa(G) \ge \alpha(G)$ is pancyclic.
\end{theorem}

Amar, Fournier, and Germa \cite{AFG91} conjectured more generally
that every non-bipartite graph $G$ with
$\kappa(G) \ge \alpha(G)$ contains cycles of every length
from $4$ to $|G|$, unless $G \cong C_5$.
Lou proved the following result for triangle-free graphs.

\begin{theorem}[Lou \cite{Lou96}]\label{thm:lou}
Let $G$ be a triangle-free graph on at least four vertices
with $\kappa(G) \ge \alpha(G)$.
Then $G$ contains cycles of every length from $4$ to $|G|$,
unless $G \cong C_5$ or $G$ is a balanced complete bipartite graph.
\end{theorem}

Combining Theorems~\ref{thm:main} and~\ref{thm:lou}, we obtain
the following corollary, which confirms the conjecture of
Amar, Fournier, and Germa for all sufficiently large graphs
and makes the exceptional family explicit.

\begin{corollary}\label{cor:afg}
There exists an absolute constant $n_0$ such that every graph
$G$ on at least $n_0$ vertices satisfying
$\kappa(G) \ge \alpha(G)$ is either a balanced complete
bipartite graph or contains cycles of every length
from $4$ to $|G|$.
\end{corollary}

\paragraph{Proof outline.}
Instead of partitioning target cycle lengths into three ranges
uniformly across all graph orders as in Letzter's proof~\cite{Let26},
we introduce a self-contained two-regime framework based on how the
order $n=|G|$ scales relative to $a=\alpha(G)$. First, the
Chv\'atal--Erd\H{o}s theorem~\cite{CE72} guarantees that $G$ is
Hamiltonian with minimum degree at least $a$. Consequently, the
classical theorem of Brandt, Faudree, and Goddard~\cite{BFG98} settles
all orders $n\le 4a-1000$, while the theorem of Dragani\'c, Munh\'a
Correia, and Sudakov~\cite{DMCS24a} settles all orders $n\ge 3a^2$. We
may therefore assume throughout that $4a-1000<n<3a^2$, which ensures in
particular that $a>\sqrt{n/3}$ grows with $n$ and that $n>7a/2$. We
then divide the parameter plane at $n=\eta_0 a^2$ (for a small
absolute constant $\eta_0>0$) into two structural regimes.

In the \emph{super-root connectivity regime} ($4a-1000<n\le \eta_0 a^2$),
the connectivity and minimum degree satisfy $\kappa(G)\ge a\ge
\sqrt{n/\eta_0}$, and no intermediate cycle-length regime arises at
all. Below $\delta_1 a$, we construct a dense switching subgraph whose
edges are all witnessed by $i$-cycles externally disjoint from the
subgraph for a single uniform length $i\in\{3,5\}$: when many vertices
have rich
neighbourhoods we obtain $3$-cycle witnesses directly, whereas
otherwise either the triangle-free vertex set spans $\Omega(na)$ edges
witnessed by $5$-cycles (using $n>7a/2$) or isolated-vertex subsets
inside neighbourhoods generate pure $5$-cycle witnesses without
appealing to matching duality. Combining this switching subgraph with
an even-cycle Tur\'an bound gives all cycle lengths up to $\delta_1 a$.
Above $\delta_1 a$, we grow an adjustable cycle with step bound
$b=\lfloor 60n/a\rfloor$. Because $b\le 60\eta_0 a$ is smaller than the
number of short chords on our initial adjustable path, any overshoot
past $\ell$ is removed in a single chord-shortening step without
rerouting paths outside the chorded segment. When the cycle stops below
$\ell$, every component outside it is $P_5$-free. At the threshold $\kappa(G)=\alpha(G)$, a two-vertex component can no
longer be split trivially by connectivity alone; Lemma~\ref{lem:K2ext}
resolves this critical obstruction by showing that a $K_2$ component
always extends any non-bipartite cycle by one net vertex while missing
at most three cycle edges (with an alternating bipartite configuration
as the sole obstruction), and Lemmas~\ref{lem:properabsorb}--\ref{lem:P5main}
combine this with $\{1,2\}$-vertex component reserves in place of
tree-remainder casework.

In the \emph{quadratic order regime} ($\eta_0 a^2<n<3a^2$), every
relevant parameter has order $\Theta(\sqrt n)$. Cycle lengths up to
$\lfloor n/(5a)\rfloor$ follow directly from the classical
cycle-complete Ramsey bounds~\cite{CLRZ00,EFRS78}. To bridge the
bounded-ratio window
$[\lfloor n/(5a)\rfloor+1, M_0 a-1]$ at scale $\Theta(\sqrt n)$, we
construct a short seed cycle of length at most $\lfloor n/(5a)\rfloor$
carrying $\Omega(a)$ short chords (Lemma~\ref{lem:quad-seed}) and prove
a linear-scale cycle--fan connector (Lemma~\ref{lem:quad-step}) that
increments path lengths in steps of order $\Theta(a)$. Finally, a
unified large-cycle theorem (Theorem~\ref{thm:abovethresh}) handles the
upper ranges of both regimes simultaneously, combining $P_5$-free
remainder absorption below $\ell$ with direct chord bypassing (in the
super-root regime) or independence-number path shortening from
\cite{DMCS24a,DMCS24b} (in the quadratic regime) above $\ell$. Our proof
does not use Letzter's main theorem~\cite{Let26} as a black box:
instead, we develop a self-contained equality-case version of the
short-chord and rotation-extension framework, together with our
two-regime parameter split, the $K_2$-extension absorption arguments,
and the matching-free switching and cycle--fan constructions. This
yields an alternative self-contained proof of Letzter's theorem when
$\kappa(G)>\alpha(G)$ and establishes the equality-case result of
Theorem~\ref{thm:main}.

\paragraph{Organisation of the paper.}
Section~\ref{sec:prelim} sets up notation, establishes basic properties
of short chords, collects classical external tools, and reduces
Theorem~\ref{thm:main} to the two regime propositions
(Propositions~\ref{prop:superroot} and~\ref{prop:quadratic}).
Section~\ref{sec:growth} develops the degree-calibrated cycle-growth
and $P_5$-free remainder-absorption machinery shared by the upper ends
of both regimes. Proposition~\ref{prop:superroot} (the super-root
connectivity regime) is proved in Section~\ref{sec:superroot}, and
Proposition~\ref{prop:quadratic} (the quadratic order regime) is proved
in Section~\ref{sec:quadratic}.

\section{Preliminaries and two-regime reduction}\label{sec:prelim}

\subsection{Notation and short chords}

All graphs considered in this paper are finite and simple. For a graph
$H$, we write $V(H)$ and $E(H)$ for its vertex and edge sets, and put
$|H|:=|V(H)|$ and $e(H):=|E(H)|$. For $X\subseteq V(H)$, let $H[X]$
denote the subgraph induced by $X$, and write $H-X:=H[V(H)\setminus X]$.
Deleting an edge $e$ from $H$ is denoted by $H-e$; we write $V(e)$ for
the two endpoints of an edge $e$, and $V(E):=\bigcup_{e\in E}V(e)$ for
an edge set $E$.

For $v\in V(H)$, let $N_H(v)$ be its neighbourhood in $H$, put
$d_H(v):=|N_H(v)|$, and let $\delta(H)$ denote the minimum degree of
$H$. For $X\subseteq V(G)$, let $N_G(X)$ denote its external
neighbourhood, namely the set of vertices in $V(G)\setminus X$ adjacent
to at least one vertex of $X$. When $H\subseteq G$ and
$X\subseteq V(G)\setminus V(H)$, we put $N_H(X):=N_G(X)\cap V(H)$, and
when $X=\{x\}$ we write $N_H(x)$ and $d_H(x):=|N_H(x)|$. Subscripts are
omitted when the ambient graph is clear. The distance $\dist_H(x,y)$ is
the length of a shortest $xy$-path in $H$ (and $\infty$ if no such path
exists).

For a positive integer $k$, put $[k]:=\{1,\dots,k\}$. For real numbers
$x\le y$, put $[x,y]:=\{j\in\mathbb Z:x\le j\le y\}$. All logarithms are
natural, and $\sqcup$ denotes disjoint union. We write $K_s$ for the
complete graph on $s$ vertices.

\paragraph{Paths, cycles, and cyclic shifts.}
For a path $P$, its order is $|P|=|V(P)|$ and its length is
$\ell(P)=|E(P)|=|P|-1$; one-vertex paths are permitted. For a cycle
$C$, its order $|C|$ coincides with its length. We write $P_k$ and
$C_k$ for a path and cycle on $k$ vertices, respectively. The notation
$v_1\dots v_t$ denotes the path with consecutive edges $v_iv_{i+1}$,
and $(v_1\dots v_t)$ denotes the cycle obtained by adding the edge
$v_tv_1$. If an $xy$-path $P$ and a $yz$-path $Q$ share only the vertex
$y$, we write $xPyQz$, or $PQ$, for their concatenation. For two
distinct internally vertex-disjoint $xy$-paths $P$ and $Q$, we write
$(xPyQx)$, or $(PQ)$, for the cycle they form. The set of internal
vertices of a path $P$ is written $V_{\mathrm{int}}(P)$. A graph is
called \emph{$P_k$-free} if it contains no (not necessarily induced)
subgraph isomorphic to $P_k$; in particular, a $P_5$-free graph has no
path of length four.

Given an oriented cycle $C$ and $u\in V(C)$, let $u^-$ and $u^+$ denote
its predecessor and successor along $C$, and more generally let
$u^{-i}$ and $u^{+i}$ denote the vertices reached after $i$ steps
backwards and forwards, respectively. For $W\subseteq V(C)$ and
$i\ge 1$, put $W^{-i}:=\{w^{-i}:w\in W\}$ and
$W^{+i}:=\{w^{+i}:w\in W\}$, abbreviated to $W^-$ and $W^+$ when
$i=1$; statements written with $W^\pm$ hold separately for $W^-$ and
for $W^+$. For distinct $u,v\in V(C)$, let $C_{u\to v}$ and
$C_{u\leftarrow v}$ be the arcs from $u$ to $v$ following and opposing
the orientation of $C$, respectively; for $u,v\in V(P)$, let
$P_{u\to v}$ be the subpath of $P$ between $u$ and $v$. When $u=v$,
each of these symbols denotes the trivial path $u$.

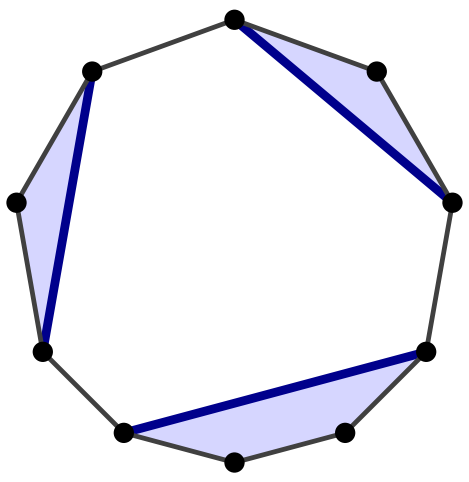
\begin{figure}[htbp]
  \centering
  \begin{tikzpicture}[scale=1.22]
    \begin{scope}[on background layer]
      \fill[softfill] (90:1.2) -- (50:1.2) -- (10:1.2) -- cycle;
      \fill[softfill] (210:1.2) -- (170:1.2) -- (130:1.2) -- cycle;
      \fill[softfill] (330:1.2) -- (300:1.2) -- (270:1.2) -- (240:1.2) -- cycle;
    \end{scope}
    \draw[highedge] (90:1.2) -- (10:1.2);
    \draw[highedge] (210:1.2) -- (130:1.2);
    \draw[highedge] (330:1.2) -- (240:1.2);
    \foreach \ang/\nxt in {90/50, 50/10, 10/-30, -30/-60, -60/-90, -90/-120, -120/-150, -150/-190, -190/-230, -230/-270} {
      \draw[baseedge] (\ang:1.2) -- (\nxt:1.2);
    }
    \foreach \ang in {90, 50, 10, -30, -60, -90, -120, -150, -190, -230} {
      \node[vtx] at (\ang:1.2) {};
    }
  \end{tikzpicture}
  \caption{A cycle with three pairwise non-intersecting short chords: two of length $2$ and one of length $3$.}
  \label{fig:chords}
\end{figure}

\paragraph{Short chords.}
A \emph{chord} of a path or cycle is an edge joining two of its
nonconsecutive vertices. Its \emph{length} is the length of the subpath
between its ends (on a path) or the length of a shortest arc between
its ends (on a cycle); such a subpath or shortest arc is called a
\emph{supporting path} of the chord. A collection of chords is
\emph{pairwise non-intersecting} if their supporting paths can be
chosen pairwise edge-disjoint. Throughout this paper, a \emph{short
chord} means a chord of length $2$ or $3$; see Figure~\ref{fig:chords}.

We begin with three elementary facts about constructing, shortening,
and preserving short-chord configurations; the first adapts
\cite[Lemma~3.1]{Let26} from $\delta(G)>\alpha(G)$ to the equality case
$\delta(G)\ge\alpha(G)$ when $G$ contains a triangle.

\begin{lemma}\label{lem:shortchords}
Let $G$ be a graph containing a triangle with $\delta(G)\ge\alpha(G)=a$.
Then for every integer $1\le k\le \lfloor a/6\rfloor$, the graph $G$
contains a path $P$ of order at most $3k$ having $k$ pairwise
non-intersecting short chords, at least one of which has length $2$.
\end{lemma}

\begin{proof}
We construct paths $Q_1,\dots,Q_k$ inductively so that $|Q_i|\le 3i$
and $Q_i$ has $i$ pairwise non-intersecting short chords, including at
least one of length $2$. Choosing a triangle $(u_0 y_0 z_0)$ in $G$, we
start with $Q_1:=u_0 y_0 z_0$, which has $|Q_1|=3$ and length-$2$ chord
$u_0 z_0$.

Suppose $Q_i$ has been constructed for some $1\le i<k$, let $x$ be the
final vertex of $Q_i$ (starting from $u_0$), and set
$G':=G-(V(Q_i)\setminus\{x\})$. Since $|V(Q_i)\setminus\{x\}|\le 3i-1$,
every vertex of $G'$ has degree at least $a-3i+1$ in $G'$. If $x$ lies
in a triangle $(xyz)$ of $G'$, let $Q_{i+1}:=u_0 Q_i x y z$, gaining
the length-$2$ chord $xz$. If $x$ lies in no triangle of $G'$ but has a
neighbour $y\in N_{G'}(x)$ lying in a triangle $(yzw)$ of $G'$, then
$z,w\ne x$ and $Q_{i+1}:=u_0 Q_i x y z w$ gains the length-$2$ chord
$yw$.

Otherwise, as $a-3i+1>a/2>0$, pick $y\in N_{G'}(x)$. Neither $x$ nor
$y$ lies in a triangle of $G'$, so $N_x:=N_{G'}(x)\setminus\{y\}$ and
$N_y:=N_{G'}(y)\setminus\{x\}$ are disjoint independent sets in $G$,
each of size at least $a-3i$. Because $i\le a/6-1$, we have
$|N_x\sqcup N_y|\ge 2(a-3i)\ge a+6>\alpha(G)$, forcing an edge $zw$
with $z\in N_x$ and $w\in N_y$. Setting $Q_{i+1}:=u_0 Q_i x z w y$ gives
$|Q_{i+1}|\le 3i+3$ and adds the length-$3$ chord $xy$ with edge-disjoint
support. Thus $P:=Q_k$ has all desired properties.
\end{proof}

\begin{proposition}[{\cite{Let26}}]\label{prop:shortenP}
Let $P$ be an $xy$-path having $k$ pairwise non-intersecting short
chords, at least one of length $2$. Then for every integer
$0\le k'\le k$, there exists an $xy$-path $P'$ with $V(P')\subseteq V(P)$
and $|P'|=|P|-k'$.
\end{proposition}

\begin{proof}
Let $s_2\ge 1$ and $s_3\ge 0$ be the numbers of chosen chords of length
$2$ and $3$, respectively, so $s_2+s_3=k$. Replacing the supporting
subpath of a length-$2$ or length-$3$ chord by the chord itself omits
one or two internal vertices of that support, respectively, while
leaving all other supports untouched because they are pairwise
edge-disjoint. Put $t_3:=\min\{\lfloor k'/2\rfloor,s_3\}$ and
$t_2:=k'-2t_3\ge 0$. If $t_3=\lfloor k'/2\rfloor$, then
$t_2\in\{0,1\}$ and hence $t_2\le s_2$ since $s_2\ge 1$; if $t_3=s_3$,
then $t_2=k'-2s_3\le k-s_3=s_2$. Bypassing $t_3$ length-$3$ chords and
$t_2$ length-$2$ chords produces an $xy$-path $P'$ with
$V(P')\subseteq V(P)$ and $|P'|=|P|-(2t_3+t_2)=|P|-k'$.
\end{proof}

\begin{proposition}\label{obs:chordpres}
Let $C$ be a cycle with $t$ pairwise non-intersecting short chords, and
let $C'$ be a cycle of length at least $6$ satisfying
$|E(C)\setminus E(C')|\le s$. Then at least $t-s$ of those chords
remain pairwise non-intersecting short chords of $C'$ of the same
lengths.
\end{proposition}

\begin{proof}
Because the chosen supporting arcs on $C$ are pairwise edge-disjoint,
at most $s$ of them lose an edge in $C'$. Every surviving supporting
arc remains a path of length $2$ or $3$ along $C'$; since $|C'|\ge 6$,
it is still a shortest arc of $C'$ between its endpoints and its chord
cannot be an edge of $C'$ (otherwise that edge and the surviving
supporting arc would form a cycle of length $3$ or $4$ inside $C'$).
\end{proof}

\subsection{Classical results}

We record the standard external results invoked in our proof.

\begin{theorem}[ \cite{Diestel}]\label{thm:menger}
For disjoint vertex sets $A$ and $B$ in a graph, the maximum number of
pairwise vertex-disjoint $A$--$B$ paths equals the minimum cardinality
of a vertex set meeting every $A$--$B$ path. The vertex-to-set and
two-vertex versions hold as well.
\end{theorem}

\begin{theorem}[\cite{CE72}]\label{thm:CE}
Every graph $G$ on at least three vertices satisfying
$\kappa(G)\ge\alpha(G)$ is Hamiltonian.
\end{theorem}

\begin{theorem}[\cite{BFG98}]\label{thm:bfg}
Every $2$-connected non-bipartite graph $G$ of order $n$ with
$\delta(G)\ge n/4+250$ contains cycles of every length from its girth
to its circumference, unless its shortest odd cycle has length $7$.
\end{theorem}

\begin{theorem}[\cite{DMCS24a}]\label{thm:dmcs}
For every fixed $\varepsilon>0$, every sufficiently large Hamiltonian
graph $G$ with $|G|\ge(2+\varepsilon)\alpha(G)^2$ is pancyclic.
\end{theorem}

\begin{lemma}[ {\cite{DMCS24a,DMCS24b}}]\label{lem:shortenalpha}
Let $G$ be a graph with $\alpha(G)\le a$, and let $P$ be an $xy$-path
in $G$ with $|P|>4a$. Then $G$ contains an $xy$-path $P'$ with
$V(P')\subseteq V(P)$ and
\[
  |P|-\left\lceil\frac{20a^2}{|P|}\right\rceil \le |P'| < |P|.
\]
\end{lemma}

\subsection{Two-regime decomposition and proof of \texorpdfstring{Theorem~\ref{thm:main}}{Theorem 1.1}}

Once the classical regimes $n\le 4a-1000$ and $n\ge 3a^2$ are cleared,
Theorem~\ref{thm:main} reduces to two complementary structural
propositions separated at $n=\eta_0 a^2$.

\begin{proposition}\label{prop:superroot}
There exists an absolute constant $\eta_0\in(0,1)$ such that every
sufficiently large $n$-vertex graph $G$ containing a triangle and
satisfying $\kappa(G)\ge\alpha(G)=a$ with $4a-1000<n\le\eta_0 a^2$ is
pancyclic.
\end{proposition}

\begin{proposition}\label{prop:quadratic}
For every fixed $\eta_0\in(0,3)$, every sufficiently large $n$-vertex
graph $G$ containing a triangle and satisfying $\kappa(G)\ge\alpha(G)=a$
with $\eta_0 a^2<n<3a^2$ is pancyclic.
\end{proposition}

\begin{proof}[Proof of Theorem~\ref{thm:main}]
Fix $\eta_0\in(0,1)$ as provided by Proposition~\ref{prop:superroot},
and let $G$ be an $n$-vertex graph containing a triangle with
$\kappa(G)\ge\alpha(G)=a$, where $n$ is sufficiently large. By
Theorem~\ref{thm:CE}, $G$ is Hamiltonian; in particular, $G$ is
$2$-connected, has circumference $n$, and satisfies
$\delta(G)\ge\kappa(G)\ge a$. Since $G$ contains a triangle, it is
non-bipartite and both its girth and shortest odd-cycle length equal
$3$.

If $n\le 4a-1000$, then $\delta(G)\ge a\ge n/4+250$, so
Theorem~\ref{thm:bfg} implies that $G$ contains cycles of every length
from $3$ to $n$. If $n\ge 3a^2$, then Theorem~\ref{thm:dmcs} applied
with $\varepsilon=1$ yields pancyclicity. Finally, if
$4a-1000<n\le\eta_0 a^2$ or $\eta_0 a^2<n<3a^2$, then $G$ is pancyclic
by Proposition~\ref{prop:superroot} or Proposition~\ref{prop:quadratic},
respectively.
\end{proof}

\section{Degree-calibrated cycle growth and \texorpdfstring{$P_5$}{P5}-free absorption}\label{sec:growth}

Throughout the remainder of the paper we write $n=|G|$ and $a=\alpha(G)$.
In this section we establish the cycle-growth and remainder-absorption
tools used for large cycle lengths in both regimes. We start with the
elementary Menger-fan extensions of a cycle into an outside component.

\begin{proposition}\label{prop:compext}
Suppose that $\kappa(G)\ge\alpha(G)=a$, let $C$ be a cycle in $G$, and
let $H$ be a connected component of $G-V(C)$.
\begin{enumerate}[label=\textup{(\roman*)},nosep]
\item For every vertex $z\in V(H)$, there exist a path $Q\subseteq H$
containing $z$ and a cycle $C'$ in $G$ such that
\[
  V(C')=V(C)\cup V(Q)\qquad\text{and}\qquad |E(C)\setminus E(C')|\le 2.
\]
In particular, if $H$ is $P_5$-free, then $|C'|-|C|\le 4$.
\item If $|C|>a$, there exist a nonempty shortest path $Q\subseteq H$
(between its endpoints in $H$) and a cycle $C'$ in $G$ satisfying the
same conditions.
\end{enumerate}
\end{proposition}

\begin{proof}
Orient $C$. For (i), if some cycle edge $w^-w$ can be replaced by a
$w^-w$-path whose interior lies in $H$ and contains $z$, we are done.
Otherwise set $t:=\min\{|C|,a\}$. Since $\kappa(G)\ge a$, no set of
fewer than $t$ vertices separates $z$ from $V(C)$, so
Theorem~\ref{thm:menger} yields $t$ paths $P_1,\dots,P_t$ from $z$ to
distinct vertices $w_1,\dots,w_t\in V(C)$, pairwise disjoint except at
$z$ and internally contained in $H$. By assumption no two $w_i$ are
consecutive on $C$ and $z$ has no neighbour in $\{w_1^-,\dots,w_t^-\}$.
This rules out $t=|C|$; hence $t=a$, and the $(a+1)$-element set
$\{z,w_1^-,\dots,w_a^-\}$ spans an edge $w_i^-w_j^-$. The cycle
\[
  (z P_i w_i\, C_{w_i\to w_j^-}\, w_j^-w_i^-\,
   C_{w_i^-\leftarrow w_j}\, w_j P_j z)
\]
absorbs the path in $H$ formed by $P_i\cup P_j$ while omitting only
$w_i^-w_i$ and $w_j^-w_j$. Every path in a $P_5$-free graph has order
at most $4$.

For (ii), put $U:=N_C(V(H))$. Because $|C|>a$ and $\kappa(G)\ge a$, we
have $|U|\ge a$. If $U$ contains two consecutive vertices of $C$,
replace their common cycle edge using a shortest path in $H$ between
their $H$-neighbours. Otherwise $U$ contains no two consecutive vertices
of $C$, so $U^-\cap U=\emptyset$, and for any fixed $z\in V(H)$ the
definition of $U=N_C(V(H))$ ensures that $z$ has no neighbour in $U^-$.
Since $|U^-\cup\{z\}|=|U|+1>a$, the set $U^-$ cannot be independent (in
particular $|U|\ge 2$), and thus spans an edge $u^-v^-$. Rerouting
$(u\,C_{u\to v^-}v^-u^-C_{u^-\leftarrow v}v x P y u)$ along a shortest
path $P\subseteq H$ between $H$-neighbours $x$ of $v$ and $y$ of $u$
gives $C'$.
\end{proof}

\begin{figure}[htbp]
  \centering
  \begin{subfigure}[b]{0.47\textwidth}
    \centering
    \begin{tikzpicture}[scale=1.08]
      \begin{scope}[on background layer]
        \fill[softfill] (135:1.35) .. controls (-0.55,1.95) and (0.55,1.95) .. (45:1.35)
          arc (45:135:1.35) -- cycle;
        \fill[softfill] (175:1.35) -- (85:1.35) arc (85:175:1.35) -- cycle;
      \end{scope}
      \draw[highedge] (135:1.35) arc (135:85:1.35);
      \draw[highedge] (45:1.35) arc (45:-185:1.35);
      \draw[baseedge, dashed] (175:1.35) arc (175:135:1.35);
      \draw[baseedge, dashed] (85:1.35) arc (85:45:1.35);
      \draw[highedge] (175:1.35) -- (85:1.35);
      \draw[highedge] (135:1.35) .. controls (-0.55,1.95) and (0.55,1.95) .. (45:1.35);
      \draw[-{Stealth[length=4.5pt]}, draw=black!70, line width=0.75pt] (-65:1.53) arc (-65:-115:1.53);
      \node[font=\footnotesize] at (-90:1.03) {$E$};
      \node[font=\footnotesize] at (0,1.93) {$q$};
      \node[vtx, label={[font=\footnotesize]148:$u$}] at (135:1.35) {};
      \node[vtx, label={[font=\footnotesize]180:$u^{-i}$}] at (175:1.35) {};
      \node[hvtx] at (155:1.35) {};
      \node[vtx, label={[font=\footnotesize]32:$v$}] at (45:1.35) {};
      \node[vtx, label={[font=\footnotesize]-78:$v^{-j}$}] at (85:1.35) {};
      \node[hvtx] at (65:1.35) {};
    \end{tikzpicture}
    \caption{Two-shift rotation in Lemma~\ref{lem:protected-rotation}.}
  \end{subfigure}
  \hfill
  \begin{subfigure}[b]{0.47\textwidth}
    \centering
    \begin{tikzpicture}[scale=1.08]
      \coordinate (U) at (-1.04,2.08);
      \coordinate (V) at (1.06,2.08);
      \begin{scope}[on background layer]
        \fill[softfill] (U) -- (V) -- (20:1.35) arc (20:145:1.35) -- cycle;
        \fill[softfill] (75:1.35) -- (-20:1.35) arc (-20:75:1.35) -- cycle;
      \end{scope}
      \draw[highedge] (75:1.35) arc (75:20:1.35);
      \draw[highedge] (-20:1.35) arc (-20:-215:1.35);
      \draw[baseedge, dashed] (145:1.35) arc (145:75:1.35);
      \draw[baseedge, dashed] (20:1.35) arc (20:-20:1.35);
      \draw[highedge] (U) -- (V);
      \draw[highedge] (U) -- (145:1.35);
      \draw[highedge] (V) -- (20:1.35);
      \draw[highedge] (75:1.35) -- (-20:1.35);
      \draw[-{Stealth[length=4.5pt]}, draw=black!70, line width=0.75pt] (-75:1.53) arc (-75:-125:1.53);
      \node[vtx, label={[font=\footnotesize]155:$u$}] at (U) {};
      \node[vtx, label={[font=\footnotesize]25:$v$}] at (V) {};
      \node[vtx, label={[font=\footnotesize]175:$b$}] at (145:1.35) {};
      \node[hvtx, label={[font=\footnotesize]96:$b^+$}] at (110:1.35) {};
      \node[vtx, label={[font=\footnotesize]66:$b^{+2}$}] at (75:1.35) {};
      \node[vtx, label={[font=\footnotesize]5:$w$}] at (20:1.35) {};
      \node[vtx, label={[font=\footnotesize]-15:$w^+$}] at (-20:1.35) {};
    \end{tikzpicture}
    \caption{Unit-step $K_2$-extension in Lemma~\ref{lem:K2ext}.}
  \end{subfigure}
  \caption{Cycle reroutings in Section~\ref{sec:growth}; thick edges trace the rerouted cycle and hollow vertices are omitted from $C$.}
  \label{fig:reroute}
\end{figure}
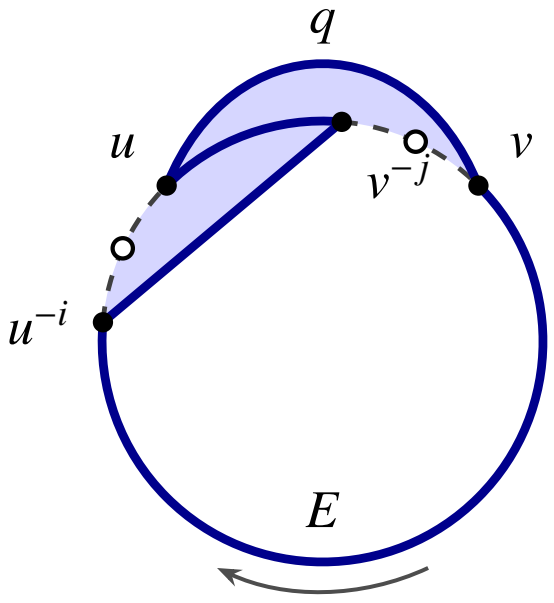
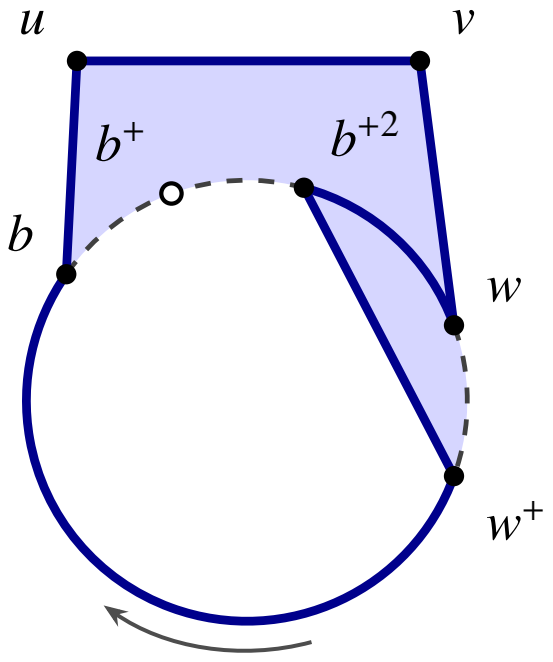

We next isolate and abstract the two-shift predecessor rotation
principle (cf.\ \cite[Claim~4.10]{Let26}) that rules out long paths
outside a maximal protected cycle; see Figure~\ref{fig:reroute}(a).

\begin{lemma}\label{lem:protected-rotation}
Let $\alpha(G)\le a$, let $C$ be an oriented cycle in $G$, let
$E\subseteq E(C)$, and let $b\ge 5$ be an integer. Suppose that no
cycle $C'$ in $G$ satisfies $|C|<|C'|\le |C|+b$ and $E\subseteq E(C')$.
Let $Z\subseteq U\subseteq V(C)$, where every vertex of $U$ has cyclic
distance at least $4$ on $C$ from all endpoints of edges in $E$, and
assume $|C|\ge 6$ whenever $Z\ne\emptyset$. Suppose that any two
distinct vertices $u,v\in U$ can be joined by a path in $G$ having
between $1$ and $b$ internal vertices, all outside $C$, and that this
path can be chosen with at least $5$ internal vertices whenever
$\{u,v\}\cap Z\ne\emptyset$. Then $C$ has at least $|U|+|Z|-a$ pairwise
non-intersecting chords of length $2$; moreover, $|U|\le a$ if
$Z=\emptyset$.
\end{lemma}

\begin{proof}
Whenever $u\in Z$ and $v\in U$ are distinct, their cyclic distance on
$C$ is at least $4$: otherwise replacing a shortest arc of $C$ between
$u$ and $v$ (which avoids $E$ and has at most $2$ internal vertices) by
an outside $uv$-path with between $5$ and $b$ internal vertices produces
a forbidden cycle retaining $E$. In particular, $U^-\cap Z^{-3}=\emptyset$
(since $|C|\ge 6$ rules out $z^-=z^{-3}$ for $z\in Z$, while $v^-=z^{-3}$
with $v\in U\setminus\{z\}$ would give $v=z^{-2}$, at cyclic distance at
most $2$ from $z$). Because cyclic shifts along $C$ are bijections on
$V(C)$, it follows that $|S|=|U|+|Z|$ for $S:=U^-\sqcup Z^{-3}$, and
every vertex of $S$ has a unique representation $u^{-i}$ with
$(u,i)\in (U\times\{1\})\sqcup (Z\times\{3\})$.

We claim that every edge of $G[S]$ has the form $z^-z^{-3}$ for some
$z\in Z$. Let $xy\in E(G[S])$, and write its endpoints in their unique
representations $x=u^{-i}$ and $y=v^{-j}$ with
$(u,i),(v,j)\in (U\times\{1\})\sqcup (Z\times\{3\})$. Since $x\ne y$, we
have $(u,i)\ne (v,j)$. If $u=v$, then $\{i,j\}=\{1,3\}$; whichever of
$i,j$ equals $3$ forces $u\in Z$, so $xy=z^-z^{-3}$ with $z:=u\in Z$
(note that if $u\in U\setminus Z$ satisfies $u^{-3}\in S$, then
$u^{-3}\notin Z^{-3}$ as $u\notin Z$, so $u^{-3}=v^-$ for
$v:=u^{-2}\in U\setminus\{u\}$, which falls under the case $u\ne v$ with
$i=j=1$ below).

Suppose now that $u\ne v$. If $i=j=1$ and $u,v$ are consecutive on $C$,
replacing the edge of $C$ between them (which avoids $E$) by the given
outside $uv$-path yields a forbidden cycle retaining $E$. Otherwise,
either $i=j=1$ with $u,v$ non-consecutive on $C$, or $3\in\{i,j\}$.
Whenever $3\in\{i,j\}$, membership in $(U\times\{1\})\sqcup(Z\times\{3\})$
implies $\{u,v\}\cap Z\ne\emptyset$, so $u$ and $v$ lie at cyclic
distance at least $4$ on $C$ (both directed arcs between $u$ and $v$ on
$C$ have length at least $4$) and the outside $uv$-path can be chosen
with internal order $q\in[5,b]$. Consequently, in all remaining cases
the incoming $i$-edge arc of $C$ ending at $u$ and the incoming $j$-edge
arc of $C$ ending at $v$ avoid $E$ (since $u,v\in U$ have cyclic
distance at least $4$ from $V(E)$) and are vertex-disjoint. Deleting the
edges and internal vertices of these two arcs leaves the two disjoint
arcs $C_{u\to v^{-j}}$ and $C_{v\to u^{-i}}$, which combine with the
edge $u^{-i}v^{-j}$ and the chosen outside $uv$-path (of internal order
$q$) into a simple cycle $C'$ retaining $E$; see
Figure~\ref{fig:reroute}(a). Since $|C'|=|C|+q-i-j+2$, with $q\ge 1$
when $i=j=1$ and $q\ge 5$ when $3\in\{i,j\}$, we have
$|C|<|C'|\le |C|+b$, a contradiction.

Thus every edge of $G[S]$ has the form $z^-z^{-3}$ with $z\in Z$. When
$Z=\emptyset$, the set $S=U^-$ is independent and $|U|\le a$. When
$Z\ne\emptyset$, we have $|C|\ge 6$, and because distinct vertices of $Z$
lie at cyclic distance at least $4$ on $C$, the $t:=e(G[S])$ edges of
$G[S]$ are pairwise non-intersecting chords of $C$ of length $2$ whose
two-edge supporting arcs $z^{-3}z^{-2}z^-$ are pairwise vertex-disjoint.
Deleting $z^{-3}$ from each of these $t$ edges leaves an independent
subset of $S$ of size $|S|-t=|U|+|Z|-t\le a$, so $t\ge |U|+|Z|-a$.
\end{proof}

Applying Lemma~\ref{lem:protected-rotation} at the natural degree scale
$b=\lfloor 60n/a\rfloor$ yields our cycle-growth lemma, adapting the
maximal-cycle and $P_5$-free remainder framework of
\cite[Lemma~4.1]{Let26} to the equality threshold $\kappa(G)\ge\alpha(G)$.

\begin{lemma}\label{lem:bench}
Let $a$ be sufficiently large, let $G$ be an $n$-vertex graph with
$4a-1000<n<3a^2$ and $\kappa(G)\ge\alpha(G)=a$, and let $r$ be an
integer with $100\le r\le a/1000$. Suppose that a path $P_0$ of positive
length at most $r$ lies on a cycle in $G$ of length at most $\ell$,
where $\ell\le n$. Put $b:=\lfloor 60n/a\rfloor$. Then $G$ contains a
cycle $C$ of length at most $\ell+b$ such that either $P_0\subseteq C$,
or $|C|>a$ and $C$ has $r$ pairwise non-intersecting chords of length
$2$. Moreover, either $|C|\ge\ell$, or $|C|>a$ and $G-V(C)$ is
$P_5$-free.
\end{lemma}

\begin{proof}
Note that $n/a>4-1000/a>3.9$ for large $a$, so $b\ge 234$. Put
$d:=\lfloor 2a/5\rfloor$. Among all cycles of length at most $\ell+b$
that either contain $P_0$ or have length greater than $a$ together with
$r$ pairwise non-intersecting length-$2$ chords, choose a longest cycle
$C$ (which exists by hypothesis) and orient it. Assume $|C|<\ell$, as
otherwise we are done. Set $E:=E(P_0)$ if $P_0\subseteq C$, and let $E$
be the union of $r$ pairwise edge-disjoint two-edge chord supports
otherwise; in both cases $|E|\le 2r$. Let $J\subseteq V(C)$ consist of all vertices on $C$
at cyclic distance less than $4$ from $V(E)$, so $|J|\le 9r$. Because
no cycle of order in $(|C|,|C|+b]$ can retain all edges of $E$ without
violating the maximality of $C$, Lemma~\ref{lem:protected-rotation}
applies to $(C,E,b)$.

\emph{Step 1: Bounding shortest paths outside $C$.}
Let $H$ be any component of $G-V(C)$. We first show that no path
$P\subseteq H$ whose endpoints $x,y$ satisfy $d_H(x),d_H(y)\le d$ can
have $\lfloor 6n/a\rfloor\le |P|\le b$. Indeed, suppose such a path $P$
exists, and put $U_x:=N_C(x)\setminus J$ and $U_y:=N_C(y)\setminus J$.
Then $|U_x|,|U_y|\ge 3a/5-9r$. Applying
Lemma~\ref{lem:protected-rotation} to $U:=U_x\cup U_y$ with
$Z:=\emptyset$ (joining distinct vertices via $x$, $y$, or $P$) gives
$|U_x\cup U_y|\le a$, whence $|U_x\cap U_y|\ge a/5-18r$. At most
$|E|\le 2r$ of the consecutive arcs of $C$ between vertices of
$U_x\cap U_y$ contain an edge of $E$, leaving at least
$a/5-20r>a/6$ arcs disjoint from $E$. Since $|C|<\ell\le n$, one such
arc has length strictly less than $6n/a$, and therefore at most
$\lfloor 6n/a\rfloor-1$ internal vertices. Replacing that arc by $xPy$
retains $E$ and increases $|C|$ by between $1$ and $|P|\le b$, a
contradiction.

Next let $x,y\in V(H)$ be joined by a path of length at least $4$ in
$H$, and let $P=p_1\dots p_m$ be a shortest such path. Suppose $m>b$.
Let $F_0:=\{p_1,p_2,p_3,p_4,p_{m-3},p_{m-2},p_{m-1},p_m\}$, and select
every third vertex from $p_5,p_6,\dots,p_{\min\{b,m-4\}}$. Since
$\min\{b,m-4\}\ge b-3$, at least $\lfloor(b-5)/3\rfloor>18n/a$ vertices
are selected. For distinct selected vertices $v$, the sets
$N_H(v)\setminus F_0$ are pairwise disjoint (as any shared neighbour in
$H\setminus F_0$ would shortcut $P$ while keeping length at least $4$
via $F_0$). Each selected vertex with $d_H(v)\ge a/4$ satisfies
$|N_H(v)\setminus F_0|\ge a/4-8\ge a/5$, so fewer than $5n/a$ selected
vertices have $H$-degree at least $a/4$. Thus more than $13n/a$ selected
vertices have $H$-degree less than $a/4\le d$; the subpath of $P$
between the first and last of these has order at least
$3(\lceil 13n/a\rceil-1)+1>\lfloor 6n/a\rfloor$ and at most $b$,
contradicting the preceding paragraph. Hence any two vertices of $H$
joined by a path of length at least $4$ are joined by such a path of
order at most $b$; in particular, every shortest path in $H$ has order
at most $b$.

\emph{Step 2: Bounding $|C|$ and short chords.}
If $|C|\le a$, then $\delta(G)\ge\kappa(G)\ge a$ forces every vertex of
$C$ to have a neighbour in $H$; in this case $P_0\subseteq C$, and replacing any
edge of $E(C)\setminus E(P_0)$ using a shortest path in $H$ (of order
at most $b$) contradicts maximality. Hence $|C|>a$. Moreover, $C$
cannot have $r+2$ pairwise non-intersecting length-$2$ chords, since
Proposition~\ref{prop:compext}(ii) would extend $C$ by a shortest path
in $H$ (order at most $b$) while missing at most two edges of $C$,
preserving at least $r$ length-$2$ chords and contradicting maximality.

\emph{Step 3: Excluding $P_5$ in $H$.}
First suppose $H$ contains a path of length at least $4$ whose ends
$x,y$ satisfy $d_H(x),d_H(y)\le d$. By Step~1 we may assume this path
has order at most $b$. With $U_x,U_y$ as in Step~1, apply
Lemma~\ref{lem:protected-rotation} to $U:=U_x\cup U_y$ and
$Z:=U_x\cap U_y$ (routing pairs meeting $Z$ through opposite ends of
the $xy$-path so that at least $5$ internal vertices are used). This
produces $|U_x|+|U_y|-a\ge a/5-18r>r+1$ pairwise non-intersecting
length-$2$ chords on $C$, contradicting Step~2.

Suppose finally that $H$ contains $P_5$. Then a longest path in $H$ has
length at least $4$, so at least one end has $H$-degree greater than
$d$, yielding a cycle $D_0\subseteq H$ of length at least $d+2\ge 8$.
Choose $v_1\in V(H)$ with $d_H(v_1)\le d$ if such a vertex exists, and
arbitrarily otherwise; walking from $v_1$ to $D_0$ and around $D_0$
shows that the maximum length $m-1$ of a path in $H$ starting at $v_1$
is at least $d+1\ge 4$. Among all paths $P=v_1\dots v_m$ in $H$ of
length $m-1$ starting at $v_1$ and all indices $k\in[m-1]$ with
$v_kv_m\in E(H)$, choose $(P,k)$ minimizing $k$.

Put $A:=\{v_k,\dots,v_m\}$ and
$S_0:=\{v_{i+1}:k\le i<m,\;v_iv_m\in E(H)\}\subseteq A$. By the choice
of $v_1$ and the exclusion of two low-degree ends, $d_H(v_m)>d$.
Maximality of $m-1$ and minimality of $k$ give
$N_H(v_m)\subseteq\{v_k,\dots,v_{m-1}\}$, so $|S_0|=d_H(v_m)>2a/5$, and
$(v_k\dots v_m)$ is a cycle spanning $A$ of length $|A|\ge 8$ whose
longer arc joins any two distinct vertices of $A$ by a path of length
at least $4$ in $H[A]$. For each $y=v_{i+1}\in S_0$, the case $i=m-1$ ($y=v_m$) is already
covered by $N_H(v_m)\subseteq A$, while for $k\le i\le m-2$ the rotated
path $v_1\dots v_i v_m v_{m-1}\dots v_{i+1}$ also has length $m-1$,
starts at $v_1$, and retains $v_1\dots v_k$; hence $N_H(y)\subseteq A$
for all $y\in S_0$.

Put $U:=N_C(A)$, and let $W\subseteq U$ consist of those vertices with
at least two neighbours in $A$. Applying
Lemma~\ref{lem:protected-rotation} to $U\setminus J$ with $Z:=\emptyset$
via shortest paths in $H$ gives $|U|\le a+9r$. Every $y\in S_0$ has
$N_H(y)\subseteq A$ and hence $d_C(y)\ge a-|A|+1$, contributing at
least $a-|A|+1-|W|$ private neighbours to $U\setminus W$. Thus
\[
  |S_0|(a-|A|+1-|W|)\le |U\setminus W|\le a+9r,
\]
and dividing by $|S_0|>2a/5$ gives $a-|A|+1-|W|<3$, so
$|A|+|W|\ge a-1$. If $|W|<a$, then $|C-W|=|C|-|W|>a-|W|$ by Step~2, and
Theorem~\ref{thm:menger} in $G-W$ gives $\min\{|A|,a-|W|\}$
vertex-disjoint paths from $A$ to $C-W$, which we truncate to have
interiors in $H-A$; if $|W|\ge a$, we take the empty collection of
paths. Let $X$ consist of $W$ together with the $C$-endpoints of these
paths, minus $J$; then $|X|\ge a-1-9r$. For any distinct $u,v\in X$,
choosing distinct neighbours $a_u,a_v\in A$ when $u\in W$ or $v\in W$
(using $|N_G(w)\cap A|\ge 2$ for $w\in W$) yields vertex-disjoint paths
from $u$ and $v$ to distinct vertices $a_u,a_v\in A$ with interiors in
$H-A$. Linking $a_u$ and $a_v$ along a longer arc of $(v_k\dots v_m)$
joins the first and last $H$-vertices $x_u\in N_H(u)$ and $x_v\in N_H(v)$
of this walk by a path of length at least $4$ in $H$; applying Step~1
to $x_u,x_v$ gives a path in $H$ of order in $[5,b]$, and hence an
outside $uv$-path of internal order in $[5,b]$.
Lemma~\ref{lem:protected-rotation} with $U=Z=X$ then yields
$2|X|-a\ge a-2-18r>r+1$ pairwise non-intersecting length-$2$ chords on
$C$, contradicting Step~2. Thus $G-V(C)$ is $P_5$-free.
\end{proof}

To complete cycles whose complements are $P_5$-free at the sharp
threshold $\kappa(G)=\alpha(G)$ (cf.\ \cite[Lemma~4.2]{Let26} for
$\kappa(G)>\alpha(G)$), we next prove the unit-step extension lemma for
two-vertex components (see Figure~\ref{fig:reroute}(b)), followed by our
reserve-based component-peeling absorption procedure.

\begin{lemma}\label{lem:K2ext}
Let $G^*$ contain a cycle $C$, with $V(G^*)=V(C)\sqcup\{u,v\}$, and
suppose $\alpha(G^*)\le a$, $uv\in E(G^*)$, $d_{G^*}(u),d_{G^*}(v)\ge a$,
and $|N_C(u)\cup N_C(v)|\ge a$. If $G^*[V(C)]$ is non-bipartite, then
$G^*$ contains a cycle of length $|C|+1$ missing at most three edges of
$C$.
\end{lemma}

\begin{proof}
Suppose not, put $A:=N_C(u)$ and $B:=N_C(v)$, and orient $C$. Neither
$A$ nor $B$ contains two consecutive vertices on $C$ (otherwise
replacing their common edge of $C$ through $u$ or $v$ gives a
$(|C|+1)$-cycle missing one edge of $C$), so $u$ has no neighbour in
$A^\pm$ and $v$ has no neighbour in $B^\pm$. Likewise, any edge inside
$A^-$ or $A^+$ (or inside $B^-$ or $B^+$) would absorb $u$ (or $v$)
alone by predecessor or successor rotation while missing two edges of
$C$; hence $A^\pm\cup\{u\}$ and $B^\pm\cup\{v\}$ are independent sets.
Thus $|A|=|B|=a-1$, and $|A\cup B|\ge a$ forces $A\ne B$. Replacing a two-edge arc of $C$ by a three-edge path through
$uv$ is also forbidden, giving
\begin{equation}\label{eq:noswap}
  A^+\cap B^- = B^+\cap A^- = \emptyset,
\end{equation}
which in particular implies $|C|\ge 4$.

We claim that, up to swapping $u$ and $v$, some $b\in A\setminus B$
satisfies $b^+\notin B$. Otherwise $(A\setminus B)^+\subseteq B\setminus A$
and $(B\setminus A)^+\subseteq A\setminus B$ (using non-consecutiveness
within $A$ and $B$), so stepping forward from $A\setminus B$ alternates
between $A\setminus B$ and $B\setminus A$ around all of $C$. Then
$V(C)=A\sqcup B$ is partitioned into two independent sets $A=B^-$ and
$B=A^-$, contradicting that $G^*[V(C)]$ is non-bipartite.

Swapping $u$ and $v$ if needed, choose $b\in A\setminus B$ with
$b^+\notin B$. Then $b^{+2}\notin B$ by~\eqref{eq:noswap}, and
$b^{+2}\notin B^+$ since $b^+\notin B$. As $B^+\cup\{v\}$ is a maximum
independent set of size $a$ and $vb^{+2}\notin E(G^*)$, there exists
$w\in B$ with $b^{+2}w^+\in E(G^*)$. Clearly $w\notin\{b,b^+,b^{+2}\}$.
If $w=b^-$, then $b^-\in B$, $w^+=b$, and $(b^-vubb^{+2}C_{b^{+2}\to b^-})$
has length $|C|+1$ and misses only $b^-b,bb^+,b^+b^{+2}$. Otherwise
$w\notin\{b^-,b,b^+,b^{+2}\}$, so $|C|\ge 5$ and
\[
  (u b C_{b\leftarrow w^+} w^+ b^{+2} C_{b^{+2}\to w} w v u)
\]
omits only $b^+$ from $V(C)$, has length $|C|+1$, and misses only
$bb^+,b^+b^{+2},ww^+$ (see Figure~\ref{fig:reroute}(b)), a contradiction
in both cases.
\end{proof}

\begin{lemma}\label{lem:properabsorb}
Suppose that $\kappa(G)\ge\alpha(G)=a\ge 2$, let $C$ be a cycle with
$|C|>a$, and let $H$ be a component of $G-V(C)$ with $|H|\ge 3$. Then
there exist a nonempty path $Q\subseteq H$ with $V(Q)\subsetneq V(H)$
and a cycle $C'$ such that $V(C')=V(C)\cup V(Q)$ and
$|E(C)\setminus E(C')|\le 2$.
\end{lemma}

\begin{proof}
If $H$ is not an induced path, Proposition~\ref{prop:compext}(ii)
absorbs a nonempty shortest path $Q\subseteq H$ while missing at most
two edges of $C$; since $Q$ is induced and $H$ is connected and not an
induced path, $V(Q)\subsetneq V(H)$.

Suppose now that $H=x_1\dots x_s$ ($s\ge 3$) is an induced path and no
proper absorption exists. Orient $C$ and put $W_j:=N_C(x_j)$. Because
no singleton $x_j$ can be absorbed, no $W_j$ contains consecutive
vertices and $W_j^\pm\cup\{x_j\}$ are independent, so
$|W_1|=|W_s|=a-1$. For each $2\le j\le s-1$, the set
$(W_1^-\cup W_j^-)\cup\{x_1\}$ is independent: an edge inside $W_1^-$ or
$W_j^-$ absorbs $x_1$ or $x_j$ alone, an edge from $x_1$ to
$w^-\in W_j^-$ replaces $w^-w$ by $w^-x_1\dots x_jw$, and an edge
$u^-v^-$ with $u\in W_1,v\in W_j$ absorbs $x_1\dots x_j\subsetneq H$ (by
edge replacement if $u,v$ are consecutive on $C$, and by predecessor
rotation otherwise). Thus $W_j\subseteq W_1$,
and symmetrically $W_j\subseteq W_s$. Connectivity gives
$|W_1\cup W_s|\ge a$, while $|W_2|\ge a-2$ and
$W_2\subseteq W_1\cap W_s$ force $|W_2|=a-2$, $W_1=W_2\sqcup\{b_1\}$,
and $W_s=W_2\sqcup\{b_s\}$ with $b_1\ne b_s$. Now
$W_1^-\cup\{x_1,x_s\}$ has size $a+1$ with $x_1x_s\notin E(G)$, forcing
$W_s\cap W_1^-\ne\emptyset$. Non-consecutiveness within $W_1$ and $W_s$
forces $b_s=b_1^-$; reversing the orientation of $C$ gives $b_s=b_1^+$,
impossible since $|C|>a\ge 2$.
\end{proof}

\begin{lemma}\label{lem:P5peel}
Suppose that $\kappa(G)\ge\alpha(G)=a\ge 2$, let $C$ be a cycle with
$|C|>a$, and let $H$ be a nonempty $P_5$-free component of $G-V(C)$.
Then there is a cycle $C'$ with $V(C)\subseteq V(C')\subseteq V(C)\cup V(H)$,
$|C'|-|C|\le 5$, and $|E(C)\setminus E(C')|\le 8$, such that $G-V(C')$
has a component of order $1$ or $2$ inside $V(H)$.
\end{lemma}

\begin{proof}
If $|H|\le 6$, start with $C':=C$ and repeatedly apply
Lemma~\ref{lem:properabsorb} to a component of $G-V(C')$ inside $V(H)$
as long as no such component has order $1$ or $2$. Because each step
absorbs a nonempty proper subset of the chosen component, $V(H)\setminus V(C')$
remains nonempty throughout; hence at most $4$ steps occur, adding at
most $|H|-1\le 5$ vertices and missing at most $8$ edges of $C$.

Suppose now that $|H|\ge 7$, and let $P$ be a longest path in $H$, so
$3\le |P|\le 4$. Every vertex in $V(H)\setminus V(P)$ has degree $1$ in
$H$ and is adjacent solely to an internal vertex of $P$, since any
attachment to an endpoint of $P$, to two internal vertices of $P$, or to
another vertex outside $P$ would yield a longer path when $|P|=3$ or a
$P_5$ when $|P|=4$. Because $|V(H)\setminus V(P)|\ge 3$ and $P$ has at
most two internal vertices, some internal vertex $z$ of $P$ is adjacent
to at least two leaves of $H$ outside $P$. Moreover, an endpoint of $P$
adjacent to $z$ is a third leaf of $H$ at $z$, as any other edge of $H$
incident with that endpoint would combine with an outside leaf at $z$ to
extend $P$ when $|P|=3$ or form a $P_5$ when $|P|=4$. Applying
Proposition~\ref{prop:compext}(i) at $z$ absorbs a path $Q\subseteq H$
of order at most $4$ containing $z$ while missing at most $2$ edges of
$C$. Since $Q$ contains at most two leaves of $H$ (its endpoints), at
least one of the three or more leaves of $H$ at $z$ lies outside $Q$ and
becomes an isolated vertex of $G-V(C')$.
\end{proof}

\begin{lemma}\label{lem:P5main}
Suppose that $\kappa(G)\ge\alpha(G)=a\ge 2$, and let $C_0$ be a cycle
with $a<|C_0|<\ell\le n$ such that $G-V(C_0)$ is $P_5$-free,
$G[V(C_0)]$ is non-bipartite, and $C_0$ has at least $31$ pairwise
non-intersecting short chords. Then $G$ contains $C_\ell$.
\end{lemma}

\begin{proof}
Starting from $C:=C_0$ and $F:=\emptyset$, repeatedly apply
Lemma~\ref{lem:P5peel} to a component of $G-V(C)$ disjoint from $F$ and
add the vertex set of one resulting component of order $1$ or $2$ to
the vertex reserve $F\subseteq V(G)$, stopping as soon as $|C|\ge\ell$,
$|F|\ge\min\{3,\ell-|C|\}$, or no component of $G-V(C)$ disjoint from
$F$ remains; vertices in $F$ are never touched during this phase. At
most $3$ iterations occur, ending at a cycle $C_*$ with
$V(C_0)\subseteq V(C_*)$, $|C_*|\ge |C_0|\ge 62$, $|C_*|\le\ell+4$, and
$|E(C_0)\setminus E(C_*)|\le 24$, so at least $7$ short chords of $C_0$
survive on $C_*$ by Proposition~\ref{obs:chordpres}. By construction,
every component $H_1$ of $G[F]$ has order $1$ or $2$ and satisfies
$N_G(V(H_1))\subseteq V(C_*)$. Thus for any cycle $C'$ with
$V(C_*)\subseteq V(C')$ (which satisfies $|C'|>a$ and induces a
non-bipartite subgraph containing $V(C_0)$), any component $H_1$ of
$G[F\setminus V(C')]$ is a component of $G-V(C')$ of order $1$ or $2$
with $N_G(V(H_1))\subseteq V(C')$; in particular, when $H_1\cong K_2$,
the induced subgraph $G^*:=G[V(C')\sqcup V(H_1)]$ satisfies all
hypotheses of Lemma~\ref{lem:K2ext} (since $\kappa(G)\ge a$ and
$|C'|>a$ imply $|N_{C'}(V(H_1))|\ge a$).

If $|C_*|>\ell$, then $1\le |C_*|-\ell\le 4$. Notice that bypassing a
length-$3$ chord reduces the cycle order by $2$, whereas bypassing a
length-$2$ chord reduces it by $1$; hence any cycle retaining at least
$4$ pairwise non-intersecting short chords can be shortened by $2$ or by
$4$ (using length-$3$ chords when available and pairs of length-$2$
chords otherwise). If $|C_*|-\ell$ is even, it equals $2$ or $4$, so the
at least $7$ surviving short chords on $C_*$ shorten $C_*$ directly to
$C_\ell$. If $|C_*|-\ell$ is odd, then $F\ne\emptyset$ (since
$|C_*|>\ell>|C_0|$); picking a component $H_1$ of $G[F]$ and applying
Proposition~\ref{prop:compext}(i) (if $|H_1|=1$) or Lemma~\ref{lem:K2ext}
(if $|H_1|=2$) increases the cycle order by $1$ to excess $2$ or $4$
while missing at most $3$ edges of $C_*$, leaving at least $7-3=4$
surviving short chords to reach $C_\ell$.

Suppose now that $|C_*|\le\ell$. Let $D$ be a longest cycle of order at
most $\ell$ containing $V(C_*)$ and disjoint from $F$. If
$V(D)=V(G)\setminus F$, then $|D|+|F|=n\ge\ell$; otherwise an unreserved
vertex remains in $V(G)\setminus(V(D)\cup F)$, so the first phase
stopped with $|F|\ge\min\{3,\ell-|C_*|\}$ and maximality of $D$ together
with Proposition~\ref{prop:compext}(i) gives
$\ell-|D|\le\min\{3,\ell-|C_*|\}\le |F|$. Thus $|D|+|F|\ge\ell$ in both
cases. Now let $D^*$ be a longest cycle of order at most $\ell$
satisfying $V(D)\subseteq V(D^*)\subseteq V(D)\cup F$. If $|D^*|=\ell$,
we are done. Otherwise $|D^*|<\ell$, so $F\setminus V(D^*)\ne\emptyset$.
Let $H_1$ be a component of $G[F\setminus V(D^*)]$. Applying
Proposition~\ref{prop:compext}(i) to $H_1$ in $G$ produces a cycle $C'$
with $V(D^*)\subsetneq V(C')\subseteq V(D)\cup F$ and
$|C'|-|D^*|\le |H_1|\le 2$; maximality of $D^*$ forces $|C'|>\ell$,
whence $|D^*|=\ell-1$ and $H_1\cong K_2$. Applying Lemma~\ref{lem:K2ext}
to $G[V(D^*)\sqcup V(H_1)]$ then yields $C_\ell$.
\end{proof}

Combining Lemmas~\ref{lem:bench} and~\ref{lem:P5main} yields a single
large-cycle theorem covering the upper ranges of both regimes.

\begin{theorem}\label{thm:abovethresh}
Let $\beta\in(0,10^{-4}]$ be fixed, let $G$ be a sufficiently large
$n$-vertex graph containing a triangle with $\kappa(G)\ge\alpha(G)=a$
and $4a-1000<n<3a^2$, and let $\ell\le n$ be an integer.
\begin{enumerate}[label=\textup{(\roman*)},nosep]
\item If $n\le\frac{\beta}{100}a^2$ and $\ell\ge 4\beta a$, then $G$
contains $C_\ell$.
\item If $\ell\ge\frac{400}{\beta}a$, then $G$ contains $C_\ell$.
\end{enumerate}
\end{theorem}

\begin{proof}
Put $k:=\lfloor\beta a\rfloor$ and $r:=\lceil 3\beta a\rceil$; since
$a>\sqrt{n/3}$ is arbitrarily large and $\beta\le 10^{-4}$, we have
$100\le k<r\le a/1000$. By Lemma~\ref{lem:shortchords}, $G$ contains an
$xy$-path $P_0$ of length less than $3k\le 3\beta a$ having $k$ pairwise
non-intersecting short chords, including one of length $2$. Because
$\kappa(G-V_{\mathrm{int}}(P_0))\ge a-3k>a/2$, the distance spheres
separating $x$ from $y$ in $G-V_{\mathrm{int}}(P_0)$ each have size
greater than $a/2$, so a shortest $xy$-path there has length at most
$2n/a+1<3n/a$. Thus $P_0$ lies on a cycle of length less than
$3.03\beta a<\ell$ under~(i), and less than $3\beta a+9a<10a<\ell$
under~(ii).

Apply Lemma~\ref{lem:bench} to obtain a cycle $C_1$ with
$|C_1|\le\ell+\lfloor 60n/a\rfloor$. If $|C_1|<\ell$, then $|C_1|>a$,
$G-V(C_1)$ is $P_5$-free, and $C_1$ has at least $k\ge 31$ pairwise
non-intersecting short chords, including one of length~$2$ (so
$G[V(C_1)]$ contains a triangle and is non-bipartite), whence
Lemma~\ref{lem:P5main} yields $C_\ell$.

Suppose now that $|C_1|\ge\ell$. Under~(i), we have
$0\le |C_1|-\ell\le\lfloor 60n/a\rfloor\le 0.6\beta a<k<r$: if
$P_0\subseteq C_1$, shortening $P_0$ by $|C_1|-\ell$ via
Proposition~\ref{prop:shortenP} gives $C_\ell$, while if
$P_0\not\subseteq C_1$, bypassing $|C_1|-\ell$ of the $r$ pairwise
non-intersecting length-$2$ chords on $C_1$ directly gives $C_\ell$.
Under~(ii), we have $|C_1|<\ell+180a<3\ell/2$. Set $Q:=P_0$ ($k':=k$) if
$P_0\subseteq C_1$; otherwise averaging over subpaths of $C_1$ of length
$\lfloor\ell/2\rfloor$ gives such a subpath $Q$ containing at least
$k':=\lceil 3\beta a/4\rceil$ of the $r$ length-$2$ chords on $C_1$. Let
$u,v$ be the endpoints of $Q$, put
$s:=\ell-\ell(Q)\ge\lceil\ell/2\rceil\ge 200a/\beta>4a$, and choose a
shortest $uv$-path $P_2$ in $G-V_{\mathrm{int}}(Q)$ of length at least
$s$ (existing via $C_1-V_{\mathrm{int}}(Q)$). By
Lemma~\ref{lem:shortenalpha} and minimality of $P_2$,
\[
  0 \le \ell(P_2)-s < \left\lceil\frac{20a^2}{s}\right\rceil
  \le \frac{40a^2}{\ell}+1 \le \frac{\beta a}{10}+1 < k'.
\]
Shortening $Q$ by $\ell(P_2)-s$ via Proposition~\ref{prop:shortenP} and
concatenating with $P_2$ yields $C_\ell$.
\end{proof}

\section{The super-root connectivity regime}\label{sec:superroot}

In this section we prove Proposition~\ref{prop:superroot}. For cycle
lengths up to $\delta_1 a$, we combine an even-cycle Tur\'an bound of
Pikhurko~\cite{Pik12} (sharpening a classic theorem of Bondy and
Simonovits~\cite{BS74}) with a switching subgraph witnessed by cycles of
a single odd length $i\in\{3,5\}$.

\begin{theorem}[{\cite{Pik12}}]\label{thm:pikhurko}
For all integers $k\ge 2$ and $N\ge 1$, every $N$-vertex graph $H$ with
\[
  e(H) > (k-1)N^{1+1/k} + 16(k-1)N
\]
contains a cycle of length $2k$.
\end{theorem}

Because Theorem~\ref{thm:bfg} restricts us to $n>4a-1000$ (so $n\ge 7a/2$
for large $a$), we obtain a dense switching subgraph of uniform witness
length $i\in\{3,5\}$ directly from neighbourhood isolated sets (giving a
matching-free equality-case counterpart of \cite{Let26}).

\begin{lemma}\label{lem:odd5}
Suppose that $a\ge 30$, $n\ge 7a/2$, $\alpha(G)=a$, and $\delta(G)\ge a$.
Then there exist $i\in\{3,5\}$ and a subgraph $H\subseteq G$ with
$e(H)\ge na/1500$ such that every edge $e\in E(H)$ belongs to an
$i$-cycle $C_e$ in $G$ satisfying $V(C_e)\cap V(H)=V(e)$.
\end{lemma}

\begin{proof}
For each $u\in V(G)$, let $I(u)$ be the set of isolated vertices of
$G[N(u)]$. Note that $I(u)$ is an independent set in $G$, and that
$I(u)\cap I(v)=\emptyset$ whenever $uv\in E(G)$ (as any
$z\in I(u)\cap I(v)$ would be adjacent in $G[N(u)]$ to $v\in N(u)$).
Call $u$ \emph{high} if $|N(u)\setminus I(u)|\ge a/3$, and \emph{low}
otherwise, and let $W\subseteq V(G)$ be the set of high vertices.

\emph{Case 1: $|W|\ge n/10$.}
Every $u\in W$ has at least $a/3$ neighbours in $N(u)\setminus I(u)$,
each lying on an edge inside $G[N(u)]$ and hence forming a $3$-cycle
with $u$. Summing over $u\in W$ and dividing by $2$ (as each undirected edge is
counted at most once from each endpoint) yields at least
$(n/10)(a/3)/2=na/60$ distinct edges in $G$, each contained in a
$3$-cycle. Fix one witnessing $3$-cycle $C_e$ for each such edge $e$,
sample $X\subseteq V(G)$ by including each vertex independently with
probability $2/3$, and keep $e$ in $H$ (with $V(H):=X$) when
$V(e)\subseteq X$ and $V(C_e)\setminus V(e)\subseteq V(G)\setminus X$.
Each edge survives with probability $(2/3)^2(1/3)=4/27$, giving an
outcome with $i:=3$ and $e(H)\ge (4/27)(na/60)=na/405>na/1500$.

\emph{Case 2: $|W|<n/10$.}
Let $T\subseteq V(G)$ be the set of vertices lying in at least one
triangle of $G$, and put $S:=V(G)\setminus T$. If $|T|\le 2n/5$, every
$u\in S$ has $N(u)$ independent of size at least $\delta(G)\ge a$, and
hence a maximum independent set of size $a$, while every $v\in T$ has
$N(v)\cap S$ independent of size at most $a$. Counting edges inside $S$
gives
\[
  2e(G[S]) = \sum_{u\in S} d_G(u) - \sum_{v\in T} |N(v)\cap S|
  \ge (n-|T|)a - |T|a = (n-2|T|)a \ge \frac{na}{5},
\]
so $e(G[S])\ge na/10$. Moreover, for each edge $uv\in E(G[S])$, the
maximum independent sets $N(u)$ and $N(v)$ are disjoint, and
$n\ge 7a/2>2a$ gives a vertex $z\in V(G)\setminus(N(u)\cup N(v))$;
maximality of $N(u)$ and $N(v)$ yields neighbours $x\in N(u)$ and
$y\in N(v)$ of $z$ (with $x\ne v$ and $y\ne u$ since
$z\notin N(u)\cup N(v)$), forming the $5$-cycle $(uvyzx)$.

Suppose instead that $|T|>2n/5$, so $|T\setminus W|>3n/10$. Let
$T_0\subseteq T\setminus W$ consist of those low vertices
$u\in T\setminus W$ having no neighbour $w\in N(u)$ that lies in a
triangle $(vwx)$ with $v\in (T\setminus W)\setminus\{u\}$. Choosing one
triangle $C_u$ through each $u\in T_0$, both remaining vertices of $C_u$
lie in $W$, and the triangles $\{C_u:u\in T_0\}$ are pairwise
vertex-disjoint (if $C_u$ and $C_{u'}$ met at $w$ for $u\ne u'$, then
$uw\in E(G)$ and $C_{u'}$ would place $u\notin T_0$). Hence
$|T_0|\le |W|/2<n/20$, leaving $|(T\setminus W)\setminus T_0|>n/4$.

For each $u\in (T\setminus W)\setminus T_0$, pick $w\in N(u)$ and a
triangle $(vwx)$ with $v\in (T\setminus W)\setminus\{u\}$. Since $u$ and
$v$ are low, $|I(u)|,|I(v)|>2a/3$. Put $I:=I(u)\setminus\{u,v,w,x\}$ and
$J:=I(v)\setminus\{u,v,w,x\}$; because $I(u)$ is independent, $(vwx)$ is
a triangle (so $w,x\notin I(v)$), and $u\notin I(u)$, $v\notin I(v)$, we
have $|I|,|J|>2a/3-1$. Let
$I'\subseteq I\setminus J$ consist of those vertices with no neighbour
in $J\setminus I$. Since $I'\cup J$ is independent in $G$, we have
$|I'|+|J|\le a$ and hence $|I\setminus I'|\ge |I|+|J|-a>a/3-2\ge 4a/15$
(as $a\ge 30$). For each $z\in I\cap J$, the relation
$I(u)\cap I(v)\ne\emptyset$ implies $uv\notin E(G)$ and thus $u\ne x$,
so $(uzvxw)$ is a simple $5$-cycle; for each
$z\in(I\setminus J)\setminus I'$, picking a neighbour $t\in J\setminus I$
gives the simple $5$-cycle $(uztvw)$. Thus each of the more than $n/4$
vertices $u\in (T\setminus W)\setminus T_0$ initiates more than $4a/15$
simple $5$-cycles with distinct second vertices; since each undirected
edge $uz$ is counted at most twice, this yields at least
$(n/4)(4a/15)/2=na/30$ distinct edges on $5$-cycles.

In both subcases of Case~2, $G$ has at least $na/30$ edges on
$5$-cycles. Fix one witnessing $5$-cycle $C_e$ per edge, sample
$X\subseteq V(G)$ independently with probability $2/5$, and keep $e$ in
$H$ (with $V(H):=X$) when $V(e)\subseteq X$ and
$V(C_e)\setminus V(e)\subseteq V(G)\setminus X$. Each edge survives with
probability $(2/5)^2(3/5)^3=108/3125$, giving an outcome with $i:=5$ and
$e(H)\ge(108/3125)(na/30)>na/900>na/1500$.
\end{proof}

\begin{proof}[Proof of Proposition~\ref{prop:superroot}]
Set $\beta:=5\times 10^{-7}$, $\delta_1:=4\beta=2\times 10^{-6}$, and
$\eta_0:=\beta/100=5\times 10^{-9}$. Let $G$ be a sufficiently large
$n$-vertex graph containing a triangle with $\kappa(G)\ge\alpha(G)=a$
and $4a-1000<n\le\eta_0 a^2$. Then $a\ge\sqrt{n/\eta_0}$ is arbitrarily
large and $n\ge 7a/2$. Length $3$ is given; fix $\ell\in[4,n]$. If
$\ell\ge 4\beta a$, then Theorem~\ref{thm:abovethresh}(i) yields
$C_\ell$ directly.

Assume now that $4\le\ell<\delta_1 a$, and let $i\in\{3,5\}$ and
$H\subseteq G$ (with $e(H)\ge na/1500$) be given by
Lemma~\ref{lem:odd5}. If $\ell=i=5$, any cycle $C_e$ with $e\in E(H)$
gives $C_5$. Otherwise put $k:=\ell/2$ when $\ell$ is even and
$k:=(\ell-i+2)/2$ when $\ell$ is odd, so $2\le k\le\delta_1 a$. Put
$N:=|H|\le n$. For $k\ge\log n$, the right-hand side of
Theorem~\ref{thm:pikhurko} is at most $(e+16)\delta_1 na<na/1500$. For
$2\le k<\log n$, we have $(k-1)n^{1+1/k}\le n^{3/2}$ for large $n$
(immediately for $k=2$, and since $(\log n)n^{4/3}=o(n^{3/2})$ for
$k\ge 3$), while $n\le\eta_0 a^2$ gives $n^{3/2}\le\sqrt{\eta_0}\,na$;
hence $(k-1)N^{1+1/k}+16(k-1)N\le(\sqrt{\eta_0}+16\delta_1)na<na/1500$.
Theorem~\ref{thm:pikhurko} therefore supplies a $2k$-cycle in $H$, which
is $C_\ell$ when $\ell$ is even and becomes $C_\ell$ upon replacing one
edge $e$ by $C_e-e$ when $\ell$ is odd.
\end{proof}

\section{The quadratic order regime}\label{sec:quadratic}

In this final section we prove Proposition~\ref{prop:quadratic}, where
$\eta_0 a^2<n<3a^2$ and every scale is $\Theta(\sqrt n)$. Recall that
$r(C_\ell,K_s)$ denotes the minimum $N$ such that every $N$-vertex graph
contains $C_\ell$ or an independent set of size $s$. Classical bounds of
Erd\H{o}s, Faudree, Rousseau, and Schelp~\cite{EFRS78} and of Caro, Li,
Rousseau, and Zhang~\cite{CLRZ00} suffice here.

\begin{theorem}[\cite{CLRZ00,EFRS78}]\label{thm:efrs}
For all integers $\ell\ge 3$ and $s\ge 2$, writing
$x=\lfloor(\ell-1)/2\rfloor$, we have
\[
  r(C_\ell,K_s) \le \big((\ell-2)(s^{1/x}+2)+1\big)(s-1),
\]
and moreover $r(C_4,K_s)=o(s^2)$ as $s\to\infty$.
\end{theorem}

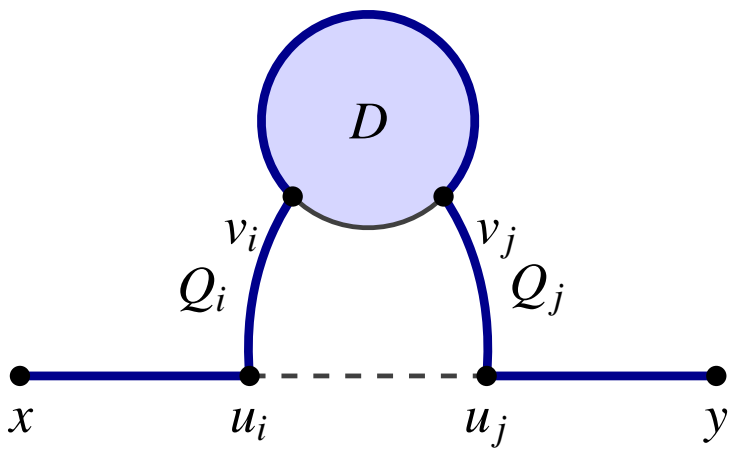
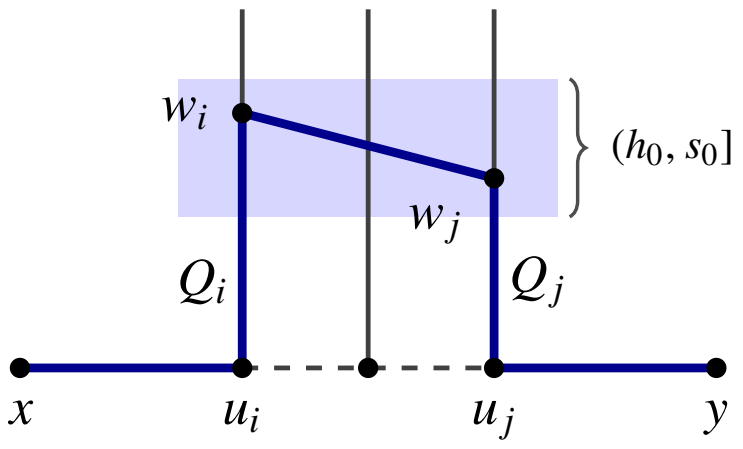
\begin{figure}[htbp]
  \centering
  \begin{subfigure}[b]{0.47\textwidth}
    \centering
    \begin{tikzpicture}[scale=0.98]
      \begin{scope}[on background layer]
        \fill[softfill] (0,1.72) circle (0.72);
      \end{scope}
      \draw[highedge] ($(0,1.72)+(225:0.72)$) arc (225:-45:0.72);
      \draw[baseedge] ($(0,1.72)+(-45:0.72)$) arc (-45:-135:0.72);
      \node[font=\footnotesize] at (0,1.72) {$D$};
      \draw[highedge] (-2.35,0) -- (-0.8,0);
      \draw[baseedge, dashed] (-0.8,0) -- (0.8,0);
      \draw[highedge] (0.8,0) -- (2.35,0);
      \draw[highedge] (-0.8,0) .. controls (-0.85,0.6) and (-0.65,1.0) .. ($(0,1.72)+(225:0.72)$);
      \draw[highedge] (0.8,0) .. controls (0.85,0.6) and (0.65,1.0) .. ($(0,1.72)+(-45:0.72)$);
      \node[font=\footnotesize] at (-1.12,0.58) {$Q_i$};
      \node[font=\footnotesize] at (1.14,0.58) {$Q_j$};
      \node[vtx, label={[font=\footnotesize]below:$x$}] at (-2.35,0) {};
      \node[vtx, label={[font=\footnotesize]below:$u_i$}] at (-0.8,0) {};
      \node[vtx, label={[font=\footnotesize]below:$u_j$}] at (0.8,0) {};
      \node[vtx, label={[font=\footnotesize]below:$y$}] at (2.35,0) {};
      \node[vtx, label={[font=\footnotesize]185:$v_i$}] at ($(0,1.72)+(225:0.72)$) {};
      \node[vtx, label={[font=\footnotesize]-5:$v_j$}] at ($(0,1.72)+(-45:0.72)$) {};
    \end{tikzpicture}
    \caption{Short-fan case ($\ell(Q_i),\ell(Q_j)\le s_0$).}
  \end{subfigure}
  \hfill
  \begin{subfigure}[b]{0.47\textwidth}
    \centering
    \begin{tikzpicture}[scale=0.98]
      \begin{scope}[on background layer]
        \fill[softfill] (-1.28,1.02) rectangle (1.28,1.95);
      \end{scope}
      \draw[decorate, decoration={brace, amplitude=3pt}, draw=black!70, line width=0.65pt]
        (1.36,1.95) -- (1.36,1.02) node[midway, right=3.5pt, font=\scriptsize] {$(h_0,s_0]$};
      \draw[highedge] (-2.35,0) -- (-0.85,0);
      \draw[baseedge, dashed] (-0.85,0) -- (0.85,0);
      \draw[highedge] (0.85,0) -- (2.35,0);
      \draw[highedge] (-0.85,0) -- (-0.85,1.72);
      \draw[baseedge] (-0.85,1.72) -- (-0.85,2.42);
      \draw[baseedge] (0,0) -- (0,2.42);
      \draw[highedge] (0.85,0) -- (0.85,1.28);
      \draw[baseedge] (0.85,1.28) -- (0.85,2.42);
      \draw[highedge] (-0.85,1.72) -- (0.85,1.28);
      \node[font=\footnotesize] at (-1.12,0.58) {$Q_i$};
      \node[font=\footnotesize] at (1.14,0.58) {$Q_j$};
      \node[vtx, label={[font=\footnotesize]below:$x$}] at (-2.35,0) {};
      \node[vtx, label={[font=\footnotesize]below:$u_i$}] at (-0.85,0) {};
      \node[vtx] at (0,0) {};
      \node[vtx, label={[font=\footnotesize]below:$u_j$}] at (0.85,0) {};
      \node[vtx, label={[font=\footnotesize]below:$y$}] at (2.35,0) {};
      \node[vtx, label={[font=\footnotesize]180:$w_i$}] at (-0.85,1.72) {};
      \node[vtx, label={[font=\footnotesize]205:$w_j$}] at (0.85,1.28) {};
    \end{tikzpicture}
    \caption{Long-fan case via $W_i\sqcup W_j$.}
  \end{subfigure}
  \caption{The two path-lengthening mechanisms of Lemma~\ref{lem:quad-step}; thick edges indicate the extended $xy$-path $P'$.}
  \label{fig:quadstep}
\end{figure}

Note that whenever $\ell\ge\lceil 2\log s\rceil+3$, we have
$x\ge\log s$ and hence $s^{1/x}\le e$, so Theorem~\ref{thm:efrs} gives
$r(C_\ell,K_s)<5\ell(s-1)$. To bridge the bounded-ratio window
$[\lfloor n/(5a)\rfloor+1,M_0 a-1]$ at scale $\Theta(\sqrt n)$ (cf.\
\cite[Lemmas~5.1 and~5.2]{Let26}), we prove two self-contained lemmas: a
short adjustable seed cycle adapting the distance-sphere construction of
\cite[Lemma~5.1]{Let26} to $\kappa(G)\ge\alpha(G)$, and a single-scale
cycle--fan connector (illustrated in Figure~\ref{fig:quadstep}).

\begin{lemma}\label{lem:quad-seed}
Let $\eta_0\in(0,3)$ and $\gamma\in(0,10^{-4}\eta_0]$ be fixed, and let
$G$ be a sufficiently large $n$-vertex graph containing a triangle with
$\kappa(G)\ge\alpha(G)=a$ and $\eta_0 a^2<n<3a^2$. Put
$m:=\lceil\gamma a\rceil$. Then $G$ contains internally vertex-disjoint
$xy$-paths $P_0$ and $P_1$ such that $\ell(P_0)<3m$, $\ell(P_1)\ge m$,
$\ell(P_0)+\ell(P_1)\le\lfloor n/(5a)\rfloor$, and $P_0$ has $m$
pairwise non-intersecting short chords, including one of length $2$.
\end{lemma}

\begin{proof}
Since $n>\eta_0 a^2$ and $\gamma\le 10^{-4}\eta_0$, we have
$n/(5a)>2000\gamma a\ge 1900m$ for large $a$. By
Lemma~\ref{lem:shortchords}, choose an $x_0y_0$-path $Q_1$ of length
less than $3m$ with $m$ required short chords, and extend it greedily
from $y_0$ by $m$ edges to a path $P=Q_1Q_2$ ending at $z_0$
($\ell(P)<4m$). Put $G':=G-V_{\mathrm{int}}(P)$, so
$\kappa(G')\ge a-4m>a/2$. If
$\dist_{G'}(x_0,z_0)\le\lfloor n/(5a)\rfloor-4m$, closing $P$ with a
shortest $x_0z_0$-path in $G'$ and setting $P_0:=Q_1$ (with
$(x,y):=(x_0,y_0)$) gives the result.

Assume instead that
$\dist_{G'}(x_0,z_0)>\lfloor n/(5a)\rfloor-4m>n/(6a)$, and let $U_j$ be
the distance-$j$ sphere from $x_0$ in $G'$ for
$1\le j\le t:=\lfloor n/(12a)\rfloor$. Each $U_j$ separates $x_0$ from
$z_0$ in $G'$, so $|U_j|\ge a/2$. Because spheres of equal parity have
no edges between them, $\sum_{j=1}^t\alpha(G[U_j])\le 2a$, so some
$i\in[t]$ satisfies $\alpha(G[U_i])\le 2a/t\le 26a^2/n<26/\eta_0$. Note
that every nonempty graph $J$ contains a nonempty induced subgraph of
minimum degree at least $|J|/\alpha(J)-1$ (otherwise iteratively
removing vertices of degree less than $|J|/\alpha(J)-1$ yields a proper
colouring of $J$ with fewer than $|J|/\alpha(J)$ colours). Applied to
$G[U_i]$, this supplies an induced subgraph $F\subseteq G[U_i]$ with
\[
  \delta(F) \ge \frac{|U_i|}{\alpha(G[U_i])}-1
  > \frac{\eta_0}{52}a - 1 > 3m + \frac{26}{\eta_0} \ge 3m + \alpha(F),
\]
using $\eta_0\ge 10^4\gamma$ and large $a$. Starting at any vertex of
$F$, we may therefore append $m$ consecutive triangles in $F$ to obtain
a path $R_0$ of length $2m$ having $m$ pairwise non-intersecting
length-$2$ chords, and extend $R_0$ in $F$ by $m$ further edges to a
path $R$ of length $3m$.
Shortest paths in $G'$ from the two endpoints of $R\subseteq U_i$ to
$x_0$ visit spheres of index strictly below $i$ outside $R$ and hence
meet $R$ only at its endpoints. Choose a common vertex $w^*$ of these
two shortest paths at maximum distance $d^*<i$ from $x_0$ in $G'$;
because each shortest path visits every sphere $U_d$ ($d^*<d<i$) once,
their subpaths between $w^*$ and $R$ are internally vertex-disjoint and
close $R$ into a simple cycle of length
$3m+2(i-d^*)\le 3m+2i\le 3m+n/(6a)\le\lfloor n/(5a)\rfloor$, where
$P_0:=R_0$ and the complementary path $P_1$ between the endpoints $x,y$
of $R_0$ satisfy all bounds.
\end{proof}

\begin{lemma}\label{lem:quad-step}
Let $0<\gamma\le 10^{-4}\eta_0<3\times 10^{-4}$ and $M_0\ge 1$ be fixed,
let $a$ be sufficiently large, and put $s_0:=\lfloor\gamma a/4\rfloor$.
Let $G_1$ be a graph with $|G_1|\ge\frac{1}{2}\eta_0 a^2$,
$\alpha(G_1)\le a$, and $\kappa(G_1)\ge a/2$. Then every $xy$-path $P$
in $G_1$ satisfying $2s_0\le\ell(P)\le M_0 a$ can be extended in $G_1$
to an $xy$-path $P'$ satisfying $\ell(P)<\ell(P')\le\ell(P)+4s_0$.
\end{lemma}

\begin{proof}
For large $a$, we have $2s_0\ge\lceil 2\log(a+1)\rceil+3$ and
$|G_1-V(P)|\ge\frac{1}{2}\eta_0 a^2-(M_0 a+1)>10s_0 a>r(C_{2s_0},K_{a+1})$,
so Theorem~\ref{thm:efrs} provides a cycle $D$ of length $2s_0$ in
$G_1-V(P)$. Because $\kappa(G_1)\ge a/2\ge 2s_0$ and $|P|>2s_0$,
Theorem~\ref{thm:menger} yields $2s_0$ pairwise vertex-disjoint
$V(D)$--$V(P)$ paths $Q_1,\dots,Q_{2s_0}$ in $G_1$. Choosing these paths
to minimize $\sum_{j=1}^{2s_0}\ell(Q_j)$ ensures that each $Q_j$ is an
induced path in $G_1$ meeting $V(D)$ solely at its start $v_j$ and
$V(P)$ solely at its end $u_j$ (with $\ell(Q_j)\ge 1$).

If at least $s_0$ of the paths $Q_j$ satisfy $\ell(Q_j)\le s_0$, then
two of their ends $u_i,u_j$ on $P$ satisfy
$1\le\dist_P(u_i,u_j)\le\lfloor M_0 a/(s_0-1)\rfloor<s_0$ for large $a$.
Replacing $P_{u_i\to u_j}$ by the concatenation of $Q_i$, a longer arc
of $D$ between $v_i$ and $v_j$ (of length in $[s_0,2s_0-1]$), and $Q_j$
produces a simple $xy$-path $P'$ with
$3\le\ell(P')-\ell(P)\le 4s_0-2$; see Figure~\ref{fig:quadstep}(a).

Otherwise more than $s_0$ of the paths $Q_j$ satisfy $\ell(Q_j)>s_0$.
Put $h_0:=\lfloor s_0/2\rfloor$ and partition $V(P)$ into
$q:=\lceil |P|/h_0\rceil\le 12M_0/\gamma$ blocks of at most $h_0$
consecutive vertices along $P$. By the pigeonhole principle, some block
contains the endpoints $u_j$ for a set $J$ of at least $s_0/q$ long
paths $Q_j$. Along each $Q_j$ ($j\in J$), let $W_j$ be the set of
vertices whose distance from $u_j$ in $Q_j$ is even and lies in
$(h_0,s_0]$; because $Q_j$ is induced, $W_j$ is an independent set of
size at least $\lfloor(s_0-h_0)/2\rfloor\ge s_0/5$. For large $a$,
\[
  \left|\bigsqcup_{j\in J} W_j\right|
  \ge \frac{s_0}{q}\cdot\frac{s_0}{5}
  \ge \frac{\gamma^3}{10^4 M_0}a^2 > a \ge \alpha(G_1),
\]
forcing an edge $w_iw_j$ in $G_1$ with $w_i\in W_i$, $w_j\in W_j$, and
$i\ne j$. Replacing $P_{u_i\to u_j}$ (of length less than $h_0$) by the
subpath of $Q_i$ from $u_i$ to $w_i$, the edge $w_iw_j$, and the subpath
of $Q_j$ from $w_j$ to $u_j$ yields a simple $xy$-path $P'$ satisfying
$h_0+4\le\ell(P')-\ell(P)\le 2s_0<4s_0$; see Figure~\ref{fig:quadstep}(b).
\end{proof}

\begin{proof}[Proof of Proposition~\ref{prop:quadratic}]
Given $\eta_0\in(0,3)$, set $\beta:=10^{-4}$,
$M_0:=400/\beta=4\times 10^6$, and $\gamma:=10^{-4}\eta_0$. Let $G$ be
a sufficiently large $n$-vertex graph containing a triangle with
$\kappa(G)\ge\alpha(G)=a$ and $\eta_0 a^2<n<3a^2$; then
$a>\sqrt{n/3}$ is arbitrarily large. Length $3$ is given; fix
$\ell\in[4,n]$. If $\ell\ge M_0 a$, then
Theorem~\ref{thm:abovethresh}(ii) yields $C_\ell$ directly.

If $4\le\ell\le\lfloor n/(5a)\rfloor$, Theorem~\ref{thm:efrs} yields
$C_\ell$: for $4\le\ell\le\lceil 2\log(a+1)\rceil+2$ we have
$r(C_\ell,K_{a+1})=o(a^2)<\eta_0 a^2<n$ uniformly (using
$r(C_4,K_{a+1})=o(a^2)$ for $\ell=4$ and $O((\log a)a^{3/2})$ for
$\ell\ge 5$), while for
$\lceil 2\log(a+1)\rceil+3\le\ell\le\lfloor n/(5a)\rfloor$ we have
$r(C_\ell,K_{a+1})<5\ell a\le n$.

Suppose finally that $\lfloor n/(5a)\rfloor<\ell<M_0 a$. Apply
Lemma~\ref{lem:quad-seed} to obtain $xy$-paths $P_0$ and $P_1$ with
$m=\lceil\gamma a\rceil$, and put $G_1:=G-V_{\mathrm{int}}(P_0)$,
$s_0:=\lfloor\gamma a/4\rfloor$, $r:=4s_0\le m$, and
$\ell':=\ell-\ell(P_0)<M_0 a$. Then
$|G_1|\ge n-3m>\frac{1}{2}\eta_0 a^2$, $\alpha(G_1)\le a$, and
$\kappa(G_1)\ge a-3m>a/2$. Choose a longest $xy$-path $P_2$ in $G_1$ of
length at most $\ell'+r$; since
$\ell(P_1)\le\lfloor n/(5a)\rfloor-\ell(P_0)<\ell'$, such a path exists
and $\ell(P_2)\ge\ell(P_1)\ge m>2s_0$. Moreover, because the $m$
pairwise edge-disjoint short-chord supports on $P_0$ each use at least
two edges, we have $\ell(P_0)\ge 2m$, and since $r=4s_0\le m$ it follows
that
\[
  \ell(P_2)\le\ell'+r=\ell-\ell(P_0)+r\le\ell-m<M_0 a.
\]
By Lemma~\ref{lem:quad-step} and
the maximality of $P_2$, we therefore have $\ell'\le\ell(P_2)\le\ell'+r$.
Shortening $P_0$ by $\ell(P_2)-\ell'\le r\le m$ via
Proposition~\ref{prop:shortenP} and joining it to $P_2$ yields $C_\ell$.
\end{proof}

\section*{Declaration on the use of generative AI}
AI tools were used to assist in discussing proof strategies, checking proofs, and polishing the exposition of this paper. The authors have carefully reviewed all outputs from these tools and take full responsibility for the mathematical content of the manuscript.

\end{document}